\documentclass[11pt,sort&compress]{elsarticle}
\usepackage[T1]{fontenc}
\usepackage{lmodern}
\usepackage{amssymb,amsmath,mathtools,amsthm}
\usepackage[margin=25mm]{geometry}
\usepackage{booktabs,microtype,xcolor}
\usepackage[colorlinks=true,allcolors=blue]{hyperref}

\newif\ifshowchanges
\showchangesfalse
\DeclareRobustCommand{\tb}[1]{{\ifshowchanges\color{blue}\fi#1}}
\numberwithin{equation}{section}
\newtheorem{theorem}{Theorem}[section]
\newtheorem{lemma}[theorem]{Lemma}
\newtheorem{corollary}[theorem]{Corollary}
\theoremstyle{definition}
\newtheorem{problem}[theorem]{Problem}

\DeclareMathOperator{\diam}{diam}
\newcommand{\D}{\mathcal{D}}
\newcommand{\F}{\mathbb{F}}
\newcommand{\G}{\Gamma}
\newcommand{\M}{\Omega}
\newcommand{\R}{\mathbb{R}}
\newcommand{\one}{\mathbf{j}}
\newcommand{\RM}{\mathrm{RM}}

\begin{document}
\begin{frontmatter}
\journal{Discrete Mathematics}

\setcounter{page}{1}
\title{Graphs with three distinct distance eigenvalues:\texorpdfstring{\\}{ }%
\tb{two} classifications and an infinite family}

\cortext[x]{Corresponding \tb{author}}
\author[1]{Sakander Hayat\corref{x}}
\ead{sakander1566@gmail.com}

\author[3]{Murad ul Islam Khan}
\ead{muradulislam@uoh.edu.pk}

\address[1]{\emph{Faculty of Science, \\
Universiti Brunei Darussalam, \\
Jln Tungku Link, Gadong \tb{BE1410,} Brunei Darussalam\vspace*{0.2cm}}}

\address[3]{\emph{Department of Mathematics,\\
University of Haripur, \tb{Haripur 22620,} Pakistan\vspace*{0.2cm}}}

\begin{abstract}
\tb{We show that the only connected unicyclic graphs with exactly three distinct distance
eigenvalues are $C_4$ and $C_5$, and that the only connected bicyclic graph with this property
is $K_{2,3}$. By deleting a first-order Reed--Muller code from a halved cube, we construct
the first infinite family of nonregular, nonbipartite graphs with exactly three distinct distance
eigenvalues. These graphs are transmission-regular and have unbounded diameter.
These results answer some open questions in the literature.}
\end{abstract}

\end{frontmatter}

\section{Introduction}\label{sec1}
\tb{Let $\G$ be a connected graph and let $\D=\D(\G)$ denote its distance matrix.
The eigenvalues of $\D$ are called the \emph{distance eigenvalues} of $\G$.}
A connected graph on at least two vertices has exactly two distinct distance eigenvalues
if and only if it is complete (see \cite[Lemma~3]{HayatKhanAlenazi2024}).
\tb{In this paper we consider connected graphs with exactly three distinct distance eigenvalues.}\\

\tb{Zhang and Lin~\cite{ZhangLin2023} showed that a tree on at least three vertices has
exactly three distinct distance eigenvalues if and only if it is a star. Hayat, Khan and
Alenazi~\cite{HayatKhanAlenazi2024} gave another proof and asked for the corresponding
characterisations of unicyclic and bicyclic graphs. Our first two results answer
Problems~1 and~2 of~\cite{HayatKhanAlenazi2024}, respectively.}

\begin{theorem}\label{thm:unicyclic}
A connected unicyclic graph $\G$ has exactly three distinct distance eigenvalues if and only if
$\G \cong C_4$ or $\G \cong C_5$.
\end{theorem}
\begin{theorem}\label{thm:bicyclic}
A connected bicyclic graph $\G$ has exactly three distinct distance eigenvalues if and only if $\G\cong K_{2,3}$.
\end{theorem}

\tb{Each of $C_4$, $C_5$ and $K_{2,3}$ is regular or bipartite. Hayat, Javaid and
Koolen~\cite[Example~2]{HayatJavaidKoolen2017} and O~\cite[Theorem~1.3]{O2026}
gave examples on $36$ and $55$ vertices, respectively, that are neither regular nor
bipartite. They are obtained by Seidel switching from the lattice graph
$K_6\square K_6$ and the triangular graph $T(11)$, respectively. Both have diameter~$2$.
Neither is \emph{transmission-regular}: in each case the row sums of the distance
matrix are not all equal. Hayat, Khan and Alenazi~\cite[Problem~3]{HayatKhanAlenazi2024} asked
for an infinite family of nonregular, nonbipartite graphs with exactly three distinct
distance eigenvalues. We give such a family.}\\

\tb{Let $m\ge 4$ be an integer and put $d=2^m$ and $N=2^{d-1}-2d$.
Index the coordinates of the binary words of length $d$ by the elements of $\F_2^m$.
The first-order Reed--Muller code $\RM(1,m)$ consists of the words
$(a\cdot p+b)_{p\in\F_2^m}$, where $a\in\F_2^m$ and $b\in\F_2$.
Let $\G_m$ be the graph on the even-weight words outside $\RM(1,m)$, two words
being adjacent if and only if their Hamming distance is~$2$.}\\

\begin{theorem}\label{thm:rmfamily}
\tb{The graph $\G_m$ is connected and transmission-regular, but neither regular nor
bipartite. It has $N$ vertices and diameter $d/2=2^{m-1}$. The distance between
any two vertices is half their Hamming distance. The distance spectrum of $\G_m$ is}
\[
\tb{\left\{\left(\frac{dN}{4}\right)^{(1)},\
           0^{(N-d-1)},\
           \left(-\frac{N}{4}\right)^{(d)}\right\}.}
\]
\end{theorem}

\tb{Here the superscripts in parentheses denote multiplicities. In particular,
Theorem~\ref{thm:rmfamily} gives further examples for the problem of determining
the connected graphs with exactly three distinct distance eigenvalues of which
the middle one is zero~\cite[Problem~6.1]{KoolenHayatIqbal2016}.}\\

\tb{Graovac, Jashari and Strunje~\cite{GraovacJashariStrunje1985} determined the distance
spectrum of a cycle, and Bapat, Kirkland and Neumann~\cite{BapatKirklandNeumann2005}
determined the inertia and determinant of the distance matrix of a unicyclic graph.
Huang and Huang~\cite{HuangHuang2019} obtained the same two cycles as in
Theorem~\ref{thm:unicyclic} for the normalised Laplacian. Unlike the number of
distinct normalised Laplacian eigenvalues, the number of distinct distance
eigenvalues does not bound the diameter, as the hypercubes~\cite{KoolenHayatIqbal2016}
and their squares~\cite{AtikPanigrahi2016} show. For further results on distance
spectra, see~\cite{AalipourEtAl2016,AouchicheHansen2014}.}\\

\tb{In Section~\ref{sec:prelim}, we recall the rank-one identity
of~\cite{KoolenHayatIqbal2016,KoolenHayatIqbal2016corr} and apply it to bridges.
In Section~\ref{sec:sparse}, we show that two leaves force a star, consider cycles
attached at one vertex and prove Theorems~\ref{thm:unicyclic} and~\ref{thm:bicyclic}.
In Section~\ref{sec:rmfamily}, we prove Theorem~\ref{thm:rmfamily}.}

\section{Preliminaries}\label{sec:prelim}

Throughout this paper, graphs are finite, simple and, unless stated otherwise, connected. A graph $\G=(V,E)$
has vertex set $V$, with $n=|V|$ vertices and \tb{$e=|E|$} edges; we write $x\sim y$ when vertices $x$ and $y$ are
adjacent. The distance between $x$ and $y$ in $\G$ is denoted by $d_\G(x,y)$, and the diameter of $\G$ by
$\diam \G=\max_{x,y\in V}d_\G(x,y)$. The \emph{distance matrix} of $\G$ is the $n\times n$ symmetric matrix
$\D=\D(\G)=(d_\G(x,y))_{x,y\in V}$. For $x\in V$,
we let $e_x\in\R^V$ denote the corresponding standard unit vector, and we let $\one\in\R^V$ denote the all-ones
vector. For any subset $S\subseteq V$ and any vector $u\in\R^V$, we set $\one_S=\sum_{x\in S}e_x$ and
$u(S)=\sum_{x\in S}u_x$. As usual, $I$ and $J$ denote the identity matrix and the all-ones matrix, respectively.
The \emph{cyclomatic number} of a graph $\G$ with $k(\G)$ connected components is $c(\G)=|E(\G)|-|V(\G)|+k(\G)$.
\tb{Thus a connected graph on $n$ vertices is \emph{unicyclic}, \emph{bicyclic} or
\emph{tricyclic} according as $e=n$, $e=n+1$ or $e=n+2$, respectively.}\\

Whenever a connected graph $\G$ has exactly three distinct distance eigenvalues, we denote them
by $\rho>\mu>\nu$ and set $s=\mu+\nu$ and $p=\mu\nu$. Such a graph has $n\ge3$ vertices
\tb{and is not complete.}\\

\tb{The following identity is due to Koolen, Hayat and Iqbal
\cite[Section~4, equation~(1)]{KoolenHayatIqbal2016}; see also
\cite[p.~629]{KoolenHayatIqbal2016corr} for its expanded form.
We include the proof to specify the normalisation of the Perron vector.}

\begin{lemma}\label{lem:perron}
Let $\G$ be a connected graph with exactly three distinct distance eigenvalues $\rho>\mu>\nu$, and
let $s=\mu+\nu$ and $p=\mu\nu$. Then $\rho$ is a simple eigenvalue of $\D$, and there exists an
eigenvector $\tb{\alpha}\in\R^V$ for $\rho$ with all entries positive such that
\[
Q:=\D^2-s\D+pI=\tb{\alpha\alpha^\top}.
\]
\end{lemma}
\begin{proof}
The matrix $\D$ is nonnegative and irreducible, so by the Perron--Frobenius \tb{theorem}~\cite[Theorem~2.2.1]{BrouwerHaemers2012}
its spectral radius is a simple eigenvalue with an entrywise positive eigenvector $u$, \tb{which we take to be a unit vector}; since
$\D$ is symmetric, the spectral radius is $\rho$. The matrix $Q=(\D-\mu I)(\D-\nu I)$ vanishes on the eigenspaces of
$\mu$ and of $\nu$ and multiplies $u$ by $(\rho-\mu)(\rho-\nu)>0$. Hence $Q=(\rho-\mu)(\rho-\nu)\,uu^\top$, and
$\tb{\alpha}=\sqrt{(\rho-\mu)(\rho-\nu)}\,u$ is the required vector.
\end{proof}

\tb{In what follows, $\alpha$ denotes the positive Perron vector normalised as in
Lemma~\ref{lem:perron}. Since $\D$ is symmetric, for all $h,h'\in\R^V$ we have}
\begin{equation}\label{eq:rankone}
\begin{aligned}
(\tb{\alpha}^\top h)(\tb{\alpha}^\top h')=h^\top Qh'
  &=(\D h)^\top(\D h')-s\,h^\top\D h'+p\,h^\top h',\\
 Qh&=(\tb{\alpha}^\top h)\,\tb{\alpha}.
\end{aligned}
\end{equation}
We call \eqref{eq:rankone} the rank-one identity. Recall also the Rayleigh principle: if $M$ is a real
symmetric matrix with least eigenvalue $\lambda_{\min}$, then $x^\top Mx\ge \lambda_{\min}\,x^\top x$ for
every vector $x$, with equality if and only if $Mx=\lambda_{\min}x$.\\

\tb{We shall use the following bounds from
\cite[Proposition~3.1(1) and~(5)]{KoolenHayatIqbal2016}.}

\begin{lemma}\label{lem:bounds}
\tb{Let $\G$ be a connected graph with exactly three distinct distance eigenvalues
$\rho>\mu>\nu$. Then}
\[
\tb{\mu\ge 1-\sqrt3,\qquad \nu\le -\diam\G\le -2.}
\]
\tb{In particular, $\nu$ is the only distance eigenvalue less than $1-\sqrt3$,
and $-1$ is not a distance eigenvalue of $\G$.}
\end{lemma}
\begin{proof}
\tb{For distinct vertices $x,y$, the Rayleigh quotient of $e_x-e_y$ is
$-d_\G(x,y)$. Taking $x,y$ at maximum distance gives $\nu\le-\diam\G$.
Since $\G$ is not complete, $\diam\G\ge2$.}
\tb{The first three vertices of a shortest path of length at least two induce
an isometric path $P_3$.} The \tb{corresponding} principal submatrix of $\D$ is the
distance matrix of the path $P_3$, with eigenvalues $1+\sqrt3$, $1-\sqrt3$ and $-2$.
By interlacing~\cite[Section~2.5]{BrouwerHaemers2012}, the second largest
eigenvalue of $\D$ is at least $1-\sqrt3$. Since $\rho$ is simple, the second
largest eigenvalue is $\mu$. \tb{The last assertion follows from $-2<-1<1-\sqrt3$.}
\end{proof}

A \emph{bridge} of a connected graph $\G$ is an edge $xy$ whose removal disconnects
$\G$; the graph $\G-xy$ then has exactly two connected components, which we call the \emph{sides} of the bridge and
denote by $X$ and $Y$ (using the same symbols for their vertex sets), with $x\in X$ and $y\in Y$.

\begin{lemma}\label{lem:bridge}
Let $xy$ be a bridge of a connected graph $\G$ with sides $X$ and $Y$, \tb{where $x\in X$ and $y\in Y$.}
\begin{enumerate}
\item[\textup{(i)}] The distance matrix satisfies
\[
\D(e_x-e_y)=\one_Y-\one_X.
\]
\item[\textup{(ii)}] If $\G$ has exactly three distinct distance eigenvalues, with $\tb{\alpha}$, $s$ and $p$ as
in Lemma~\ref{lem:perron}, then
\[
(\tb{\alpha_x}-\tb{\alpha_y})^2=n+2s+2p, \qquad \rho\,(\tb{\alpha_x}-\tb{\alpha_y})=\tb{\alpha(Y)}-\tb{\alpha(X)}.
\]
\end{enumerate}
\end{lemma}
\begin{proof}
\textup{(i)} A shortest path from a vertex $z\in X$ to $y$ ends with the edge $xy$, so that $d_\G(z,y)=d_\G(z,x)+1$ and the
$z$-entry of $\D(e_x-e_y)$ is $-1$. By symmetry, it is $1$ for $z\in Y$.

\textup{(ii)} Put $h=e_x-e_y$. By~(i) every entry of $\D h$ is $\pm1$, so that $(\D h)^\top(\D h)=n$, while $h^\top \D h=-2$ and
$h^\top h=2$. The rank-one identity \eqref{eq:rankone} for $h'=h$ gives
\[
(\tb{\alpha_x}-\tb{\alpha_y})^2=(\tb{\alpha^\top} h)^2=n+2s+2p,
\]
and, since $\D$ is symmetric and $\D \tb{\alpha}=\rho \tb{\alpha}$,
\[
\rho\,(\tb{\alpha_x}-\tb{\alpha_y})=(\D \tb{\alpha})^\top h=\tb{\alpha^\top} \D h=\tb{\alpha(Y)}-\tb{\alpha(X)}.\qedhere
\]
\end{proof}

\section{Unicyclic and bicyclic graphs}\label{sec:sparse}

\tb{We first consider leaves and cycles attached at one vertex. The results
apply to all connected graphs with exactly three distinct distance eigenvalues.}

\subsection{Leaves}\label{sec:leaves}

A \tb{\emph{leaf}} of $\G$ is a vertex of degree~$1$, and its neighbour is called its \emph{support}.

\begin{lemma}\label{lem:leaf}
Let $\G$ have exactly three distinct distance eigenvalues and a leaf $v$ with support $w$.
Then $\rho(\tb{\alpha_v}-\tb{\alpha_w})=\tb{\alpha(V)}-2\tb{\alpha_v}>0$; in particular, $\tb{\alpha_v}>\tb{\alpha_w}$.
\end{lemma}
\begin{proof}
The edge $vw$ is a bridge with sides $\{v\}$ and $V\setminus\{v\}$, and the second bridge identity
reads $\rho(\tb{\alpha_v}-\tb{\alpha_w})=\tb{\alpha(V)}-2\tb{\alpha_v}$. As $\rho>0$, it remains to show that $S:=\tb{\alpha(V)}-\tb{\alpha_v}$ exceeds $\tb{\alpha_v}$. For $x\ne v$
the eigenvalue equation at $x$ gives
\[
\rho \tb{\alpha_x}=\sum_{y\in V}d_\G(x,y)\tb{\alpha_y}>d_\G(x,v)\tb{\alpha_v},
\]
with strict inequality because $n\ge3$ and $\tb{\alpha}$ is positive. Multiplying by $\tb{\alpha_x}$ and summing over all $x\ne v$, we obtain
\[
\rho\sum_{x\ne v}\tb{\alpha_x}^2>\tb{\alpha_v}\sum_{x\ne v}d_\G(v,x)\tb{\alpha_x}=\rho\,\tb{\alpha_v}^2.
\]
Hence $S^2\ge\sum_{x\ne v}\tb{\alpha_x}^2>\tb{\alpha_v}^2$.
\end{proof}

\begin{lemma}\label{lem:twoleaves}
\tb{Let $\G$ be a connected graph with exactly three distinct distance eigenvalues.
If $\G$ has at least two leaves, then $\G$ is a star.}
\end{lemma}
\begin{proof}
\tb{Let $v$ and $v'$ be distinct leaves with supports $w$ and $w'$, respectively.
Suppose first that $w=w'$. Then} $d_\G(z,v)=d_\G(z,w)+1=d_\G(z,v')$ for every $z\notin\{v,v'\}$, and $d_\G(v,v')=2$,
so that $\D(e_v-e_{v'})=-2(e_v-e_{v'})$. Thus $-2$ is an eigenvalue of $\D$, and $\nu=-2$ by \tb{Lemma~\ref{lem:bounds}}.
\tb{The same lemma} gives $\diam \G\le2$, and since $d_\G(z,v)=d_\G(z,w)+1$, the vertex $w$ is adjacent to every other
vertex. Let $x\notin\{v,w\}$. The vector $h=e_v-e_x$ has $h^\top \D h=-2d_\G(v,x)=-4$ and $h^\top h=2$, so its Rayleigh
quotient is $\nu$, and $\D h=-2h$. Reading this equation at a vertex $y\notin\{v,w,x\}$ gives $d_\G(y,x)=d_\G(y,v)=2$. Hence
no two vertices outside $\{v,w\}$ are adjacent, \tb{so $\G$ is a star.}\\

\tb{Suppose now that $w\ne w'$. The four vertices $v,w,v',w'$ are distinct,
since two adjacent leaves would form a component of order~$2$.} Put
\[
h=e_v-e_w,\qquad h'=e_{v'}-e_{w'},\qquad t=\tb{\alpha_v}-\tb{\alpha_w},\qquad t'=\tb{\alpha_{v'}}-\tb{\alpha_{w'}};
\]
both $t$ and $t'$ are positive by the preceding lemma. The bridge identities give $\D h=\one-2e_v$, $\D h'=\one-2e_{v'}$
and $t^2=n+2s+2p=t'^2$, so that $t=t'$. Moreover,
\[
(\D h)^\top(\D h')=n-4,\qquad h^\top \D h'=h^\top\one-2h_{v'}=0,\qquad h^\top h'=0,
\]
and the rank-one identity for the pair $h,h'$ gives $tt'=n-4$. Therefore $t^2=n-4$ and $s+p=-2$.\\

\tb{By~\eqref{eq:rankone}, $Qh=t\alpha=Qh'$. Subtracting the two expressions for
$Qh$ and $Qh'$ and using $\D h=\one-2e_v$ and $\D h'=\one-2e_{v'}$, we obtain}
\begin{equation}\label{eq:twoleaves-coord}
\tb{2\D(e_v-e_{v'})=(2s+p)(e_v-e_{v'})-p(e_w-e_{w'}).}
\end{equation}
\tb{The $w$-coordinate gives $2(1-(d+1))=-p$}, where $d:=d_\G(w,w')\ge1$. Hence $p=2d$ and $s=-2-2d$.

\tb{Since $\mu$ is the larger root of $X^2-sX+p=0$, we have}
\[
\tb{\mu=-(1+d)+\sqrt{1+d^2}
     =-1+\frac{1}{\sqrt{1+d^2}+d}.}
\]
\tb{If $d\ge2$, then $\mu<-\tfrac34$, contrary to
$\mu\ge1-\sqrt3>-\tfrac34$ by Lemma~\ref{lem:bounds}. Thus $d=1$, $s=-4$ and $p=2$.
It follows that $\mu=-2+\sqrt2$ and $\nu=-2-\sqrt2$. In particular,
$\diam\G\le3$ by Lemma~\ref{lem:bounds}.}\\

Let $U:=V\setminus\{v,w,v',w'\}$ and $k:=|U|=n-4$.
For $x\in U$, equation (3.1) gives
$d_\Gamma(x,v)=d_\Gamma(x,v')$.
Since $v,v'$ are leaves and $\diam\Gamma\leq 3$,
we have
\[
d_\Gamma(x,w)=d_\Gamma(x,w')
=d_\Gamma(x,v)-1\in\{1,2\}.
\]
\tb{Let $C$ and $A$ be the numbers of vertices in $U$ at
distance $1$ and $2$ from $w$, respectively. Thus $k=A+C$.} The $w$-coordinate of $Qh=t\tb{\alpha}$ is
\[
t\tb{\alpha_w}=(\D\one)_w-2-s-p=(\D\one)_w=1+1+2+C+2A=4+k+A,
\]

and the $(w,w)$-entry of $Q=\tb{\alpha\alpha^\top}$ is
\[
\tb{\alpha_w}^2=\sum_{x\in V}d_\G(w,x)^2+p=(1+1+4+C+4A)+2=8+k+3A.
\]
Since $t^2=k$, we get $(4+k+A)^2=k(8+k+3A)$.
Expanding and cancelling common terms, we obtain
\[
  (A+4)^2=kA=A(A+C),
\]
and hence
\[
  A(C-8)=16.
\]
\tb{As $\mu$ and $\nu$ are algebraic conjugates and $\D$ is an integral matrix,
they have the same multiplicity, namely $(n-1)/2$. Taking the trace of $\D$ gives}
\[
\tb{\rho=-\frac{n-1}{2}(\mu+\nu)=2(n-1)=2k+6.}
\]

\tb{We next show that both ends of every shortest path of length~$3$ are leaves.
Let $x_0,x_1,x_2,x_3$ be such a path and put $b=\sqrt2-1$. The vector
$(1,b,-b,-1)^\top$ is an eigenvector of the distance matrix of this path for
$\nu=-2-\sqrt2$. Since the path is isometric, extending this vector by zero
gives a vector with Rayleigh quotient $\nu$ for $\D$. It is therefore a
$\nu$-eigenvector of $\D$. At a vertex $z$ outside the path we obtain}
\[
\tb{d_\G(z,x_0)-d_\G(z,x_3)
    =b\bigl(d_\G(z,x_2)-d_\G(z,x_1)\bigr).}
\]
\tb{The left-hand side is an integer. As $x_1\sim x_2$, the absolute value of
the right-hand side is at most $b<1$. Hence $z$ is equidistant from $x_0$ and
$x_3$. It is adjacent to neither, since $d_\G(x_0,x_3)=3$. This proves the claim.}\\

\tb{In particular, each of the $A$ vertices in $U$ at distance~$2$ from $w$
is at distance~$3$ from $v$ and so is a leaf. By Lemmas~\ref{lem:bridge}
and~\ref{lem:leaf}, every leaf $x$ with support $y$ satisfies $\alpha_x-\alpha_y=t$.
Since $\rho t=\alpha(V)-2\alpha_x$, all leaves have the same entry $\alpha_v$.
The vertices at distance~$2$ from $w$ are precisely $v'$ and these $A$ leaves.
The Perron equation at $w$ therefore gives}
\[
\tb{(\rho+1)\alpha_w=\alpha(V)+(A+1)\alpha_v
    =\rho t+(A+3)\alpha_v.}
\]
\tb{Multiplying by $t$ and using $t^2=k$, $t\alpha_w=4+k+A$ and
$t\alpha_v=4+2k+A$, we obtain}
\[
\tb{(2k+7)(4+k+A)=(2k+6)k+(A+3)(4+2k+A).}
\]
\tb{Collecting the terms involving $k$, we obtain
\[
  3k=(A+3)(A+4)-7(A+4)
     =(A-4)(A+4).
\]
Since $(A+4)^2=kA$, it follows that
\[
  3(A+4)^2=A(A-4)(A+4).
\]
As $A+4>0$, we obtain
\[
  A^2-7A-12=0,
\]
which is impossible, since $A$ is an integer and
the discriminant $97$ is not a square.}
\end{proof}

\begin{corollary}\label{cor:oneleaf}
\tb{Let $\G$ be a connected graph with exactly three distinct distance eigenvalues.
If $\G$ is not a star, then it has at most one leaf.}
\end{corollary}

\begin{lemma}\label{lem:supportdeg}
Let $\G$ be a connected \tb{graph on at least four vertices} with exactly three distinct
distance eigenvalues, and let $v$ be a leaf with support $w$. Then $\deg w\ge 3$.
\end{lemma}
\begin{proof}
\tb{Since $\G$ is connected and $n\ge4$, we have $\deg w\ge2$. Suppose that
$\deg w=2$ and let $u$ be the neighbour of $w$ other than $v$.} Then $wu$ is a bridge with sides $\{v,w\}$ and $V\setminus\{v,w\}$, and $vw$ is a bridge with
sides $\{v\}$ and $V\setminus\{v\}$, so that the bridge identities give
\[
(\tb{\alpha_v}-\tb{\alpha_w})^2=n+2s+2p=(\tb{\alpha_w}-\tb{\alpha_u})^2
\]
and
\[
\rho(\tb{\alpha_v}-\tb{\alpha_w})=\tb{\alpha(V)}-2\tb{\alpha_v},\qquad \rho(\tb{\alpha_w}-\tb{\alpha_u})=\tb{\alpha(V)}-2\tb{\alpha_v}-2\tb{\alpha_w}.
\]
If $\tb{\alpha_v}-\tb{\alpha_w}=\tb{\alpha_w}-\tb{\alpha_u}$, the last two equations give $\tb{\alpha_w}=0$, which is impossible. Otherwise $\tb{\alpha_v}-\tb{\alpha_w}=-(\tb{\alpha_w}-\tb{\alpha_u})$,
so that $\tb{\alpha_u}=\tb{\alpha_v}$ and
\[
\tb{\alpha(V)}-2\tb{\alpha_v}-2\tb{\alpha_w}=-(\tb{\alpha(V)}-2\tb{\alpha_v}),
\]
that is, $\tb{\alpha(V)}=2\tb{\alpha_v}+\tb{\alpha_w}=\tb{\alpha_u}+\tb{\alpha_v}+\tb{\alpha_w}$. \tb{This contradicts the positivity of $\alpha$, since $n\ge4$.}
\end{proof}

\subsection{Cycles}\label{sec:cycles}

\tb{The distance spectrum of a cycle was determined
in~\cite{GraovacJashariStrunje1985}. We give a proof that also identifies
the eigenvectors needed in Lemma~\ref{lem:attached}.}

For an integer $g\ge3$, label the vertices of $C_g$ in cyclic order as $y_0,y_1,\dots,y_{g-1}$, with indices taken
modulo $g$. For $t\in\mathbb{Z}$, let $\bar t\in\{0,1,\dots,g-1\}$ be the residue of $t$ modulo $g$ and define
$\delta(t)=\min(\bar t,g-\bar t)$, so that $\tb{d_{C_g}}(y_j,y_k)=\delta(k-j)$ and $\delta(-t)=\delta(t)$. The distance
matrix $\D_g=\D(C_g)$ is therefore the circulant matrix with first row $(\delta(0),\delta(1),\dots,\delta(g-1))$.
For each $f\in\mathbb{Z}$, set
\[
\lambda_f=\sum_{k=0}^{g-1}\delta(k)\cos\frac{2\pi fk}{g},
\]
and let $\cos_f\in\R^g$ be the vector with entries $(\cos_f)_j=\cos(2\pi fj/g)$ for $0\le j\le g-1$; also let
$\sin_1\in\R^g$ be the vector with entries $(\sin_1)_j=\sin(2\pi j/g)$.

\begin{lemma}\label{lem:cycles}
Let $g\ge3$.
\begin{enumerate}
\item[\textup{(i)}] For every integer $f$, $\cos_f$ is an eigenvector of $\D_g$ for $\lambda_f$, and $\sin_1$ is an
eigenvector of $\D_g$ for $\lambda_1$; moreover, $\lambda_1=-1$ if $g=3$ and $\lambda_1\le-2$ if $g\ge4$.
\item[\textup{(ii)}] \tb{The matrix $\D(C_3)$ has two distinct eigenvalues.
The matrices $\D(C_4)$ and $\D(C_5)$ each have three distinct eigenvalues,
namely $4,0,-2$ and $6,(-3\pm\sqrt5)/2$, respectively.
For $g\ge6$, $\D(C_g)$ has at least four distinct eigenvalues.}
\end{enumerate}
\end{lemma}
\begin{proof}
(i) Let $\omega=e^{2\pi i/g}$. The circulant matrix $\D_g$ has the eigenvectors $(\omega^{fj})_{j}$ with the
eigenvalues $\sum_k\delta(k)\omega^{fk}$, and these are the real numbers $\lambda_f$ because $\delta(g-k)=\delta(k)$.
\tb{Taking real parts gives $\cos_f$. Taking imaginary parts for $f=1$ gives
$\sin_1$, which is nonzero since $g\ge3$.}

To evaluate $\lambda_f$ for $1\le f\le g-1$ we use the second difference $\Delta\delta(k)=\delta(k-1)-2\delta(k)+\delta(k+1)$,
with indices modulo $g$. Shifting the index of summation,
\[
\sum_{k=0}^{g-1}\Delta\delta(k)\cos\frac{2\pi fk}{g}=\left(2\cos\frac{2\pi f}{g}-2\right)\lambda_f=-4\sin^2\!\left(\frac{\pi f}{g}\right)\lambda_f,
\]
and $\Delta\delta(k)=0$ wherever $\delta$ is affine on $\{k-1,k,k+1\}$. If $g=2q$ is even, the only exceptions
are $\Delta\delta(0)=2$ and $\Delta\delta(q)=-2$, and the left side is $2-2(-1)^f$; hence
\[
\lambda_f=0 \quad\text{if $f$ is even},\qquad \lambda_f=-\frac1{\sin^2(\pi f/g)}\quad\text{if $f$ is odd}.
\]
If $g=2q+1$ is odd, the exceptions are $\Delta\delta(0)=2$ and $\Delta\delta(q)=\Delta\delta(q+1)=-1$, and
since $\cos(2\pi fq/g)=\cos(2\pi f(q+1)/g)=(-1)^f\cos(\pi f/g)$, the left side is $2-2(-1)^f\cos(\pi f/g)$; hence
\[
\lambda_f=-\frac{1}{2\bigl(1-\cos(\pi f/g)\bigr)} \quad \text{if $f$ is odd}, \qquad
\lambda_f=-\frac{1}{2\bigl(1+\cos(\pi f/g)\bigr)} \quad \text{if $f$ is even}.
\]
In particular $\lambda_1=-1$ for $g=3$. For even $g\ge4$ we have $\sin^2(\pi/g)\le\frac12$ and so $\lambda_1\le-2$,
and for odd $g\ge5$ we have $\cos(\pi/g)\ge\cos(\pi/5)>\frac34$ and so $\lambda_1<-2$.

(ii) The matrix $\D(C_3)=J-I$ has the eigenvalues $2$ and $-1$. For $g=4$ and $g=5$ the first rows are $(0,1,2,1)$
and $(0,1,2,2,1)$, and
\[
\det\bigl(xI-\D(C_4)\bigr)=x(x-4)(x+2)^2, \qquad
\det\bigl(xI-\D(C_5)\bigr)=(x-6)(x^2+3x+1)^2.
\]
Let $g\ge6$. We show that the eigenvalues $\lambda_0,\lambda_1,\lambda_2,\lambda_3$ are distinct. Clearly $\lambda_0>0$.
If $g$ is even, then $\lambda_2=0$, and $\lambda_1<\lambda_3<0$ because $0<\pi/g<3\pi/g\le\pi/2$. If $g\ge7$ is odd,
put $c=\cos(\pi/g)$, so that $c>\cos(\pi/5)=(1+\sqrt5)/4$. Using $1+\cos(2\pi/g)=2c^2$ and $\cos(3\pi/g)=4c^3-3c$,
the formulas above read
\[
\lambda_1=-\frac{1}{2(1-c)}, \qquad
\lambda_3=-\frac{1}{2(1-4c^3+3c)}, \qquad
\lambda_2=-\frac{1}{4c^2}.
\]
Since $0<\cos(3\pi/g)<c$, we have $\lambda_1<\lambda_3<0$. \tb{Also,}
\[
4c^2-2(1-4c^3+3c)=2(c+1)(4c^2-2c-1)>0,
\]
\tb{as $c$ exceeds the positive root $(1+\sqrt5)/4$ of $4x^2-2x-1$.
Hence $\lambda_1<\lambda_3<\lambda_2<0<\lambda_0$.}
\end{proof}

\tb{We say that a cycle $C$ in $\G$ is \emph{attached at one vertex} $w\in V(C)$
if every vertex of $C$ other than $w$ has degree~$2$ in $\G$.}

\begin{lemma}\label{lem:attached}
If $\G$ has exactly three distinct distance eigenvalues and contains a cycle $C$ attached at one vertex, then every
vertex of $\G$ lies on $C$; that is, $\G=C$.
\end{lemma}
\begin{proof}
Suppose that $\G\ne C$, and write $C=y_0y_1\cdots y_{g-1}y_0$ with $w=y_0$. Since the vertices $y_1,\dots,y_{g-1}$
have degree~$2$ in $\G$, the cycle $C$ has no chord, there is a vertex outside $C$, and every path from a vertex
outside $C$ to a vertex of $C$ enters $C$ at $w$. Consequently
\[
d_\G(y_j,y_k)=\delta(k-j)\qquad\text{and}\qquad d_\G(x,y_j)=d_\G(x,w)+\delta(j)
\]
for all $j,k$ and all $x\notin V(C)$.

Extend $\sin_1$ and $\cos_1$ by zero outside $V(C)$ to vectors $\sigma,\gamma\in\R^V$:
\[
\sigma_{y_j}=\sin\frac{2\pi j}{g}, \qquad \gamma_{y_j}=\cos\frac{2\pi j}{g} \qquad (0\le j\le g-1),
\]
and $\sigma_x=\gamma_x=0$ for $x\notin V(C)$. On $V(C)$ the preceding lemma gives $(\D\sigma)_{y_k}=\lambda_1\sigma_{y_k}$ and $(\D\gamma)_{y_k}=\lambda_1\gamma_{y_k}$. \tb{The entries of each of $\sin_1$ and $\cos_1$ sum to zero.
Thus for $x\notin V(C)$ we have}
\[
(\D\sigma)_x=\sum_{j=0}^{g-1}\delta(j)\sin\frac{2\pi j}{g}=(\D_g\sin_1)_0=0,
\qquad
(\D\gamma)_x=\sum_{j=0}^{g-1}\delta(j)\cos\frac{2\pi j}{g}=\lambda_1.
\]
Thus $\D\sigma=\lambda_1\sigma$, and $\lambda_1$ is an eigenvalue of $\D$.

If $g=3$, then $\lambda_1=-1$, which is not an eigenvalue of $\D$ by \tb{Lemma~\ref{lem:bounds}}. If $g\ge4$,
then $\lambda_1\le-2<1-\sqrt3$, and the same \tb{lemma} gives $\lambda_1=\nu$. Since $\gamma$ vanishes outside $V(C)$,
its Rayleigh quotient is
\[
\frac{\gamma^\top \D\gamma}{\gamma^\top\gamma}=\frac{\cos_1^\top \D_g\cos_1}{\cos_1^\top\cos_1}=\lambda_1=\nu,
\]
and therefore $\D\gamma=\nu\gamma$. But at a vertex $x\notin V(C)$ we found $(\D\gamma)_x=\lambda_1\ne0$,
while $\nu\gamma_x=0$. This contradiction shows that $\G=C$.
\end{proof}

\subsection{Unicyclic graphs}\label{sec:unicyclic}

\begin{proof}[\tb{Proof of Theorem~\ref{thm:unicyclic}}]
The graphs $C_4$ and $C_5$ have three distinct distance eigenvalues by Lemma~\ref{lem:cycles}(ii).\\

Conversely, let $\G$ be a connected unicyclic graph with exactly three distinct distance eigenvalues.
\tb{Since $\G$ is not a star, it has at most one leaf by Corollary~\ref{cor:oneleaf}.
The sum of its degrees is $2n$.} If there is no leaf,
every degree is~$2$ and $\G$ is a cycle, hence $C_4$ or $C_5$ by \tb{Lemma~\ref{lem:cycles}(ii)}. Otherwise $\G$ has one leaf $v$,
one vertex $w$ of degree~$3$, and all other degrees are~$2$. The cycle $C$ of $\G$ does not contain $v$, and
it contains $w$, since a cycle all of whose vertices have degree~$2$ is a whole component. So $C$ is attached
only at $w$, and Lemma~\ref{lem:attached} gives $\G=C$, \tb{contrary to $v\notin V(C)$}.
\end{proof}

\subsection{Bicyclic graphs}\label{sec:bicyclic}

\tb{We first reduce the bicyclic case to theta graphs with at most one leaf attached.}
For integers $1\le a\le b\le c$ with $b\ge 2$, the \emph{theta graph} $\Theta(a,b,c)$ consists of two vertices
joined by three internally disjoint paths of lengths $a$, $b$ and $c$; the condition $b\ge2$ ensures that it is
simple. Attaching a leaf to a graph means adding one new vertex joined to exactly one of its vertices.
\begin{lemma}\label{lem:bistructure}
Let $\G$ be a connected \tb{bicyclic graph with at most one leaf.
If there is a leaf, suppose that its support has degree at least~$3$.}
Then one of the following holds:
\begin{enumerate}
\item[\textup{(a)}] $\G$ contains a cycle $C$ all of whose vertices but one have degree $2$ in $\G$, together with a
vertex not on $C$;
\item[\textup{(b)}] $\G\cong\Theta(a,b,c)$ with $1\le a\le b\le c$ and $b\ge 2$;
\item[\textup{(c)}] $\G$ is such a theta graph with one leaf attached.
\end{enumerate}
\end{lemma}
\begin{proof}
If $\G$ has a leaf $v$, let $\M=\G-v$; otherwise let $\M=\G$. In either case $\M$ is connected, has one more
edge than vertices, and has minimum degree at least~$2$, because the support of the leaf has degree
at least~$3$ in $\G$. \tb{Since}
\[
\tb{\sum_{x\in V(\M)}(\deg_\M x-2)=2,}
\]
\tb{either one vertex has degree~$4$ or two vertices have degree~$3$, and all
remaining vertices have degree~$2$. Suppressing the vertices of degree~$2$ leaves
one vertex with two loops, two vertices joined by three parallel edges, or two
vertices joined by an edge with a loop at each end. Thus $\M$ consists of two
cycles with one common vertex, a theta graph, or two disjoint cycles joined by a path.}
In the second case $\G$ is as in~(b) or~(c). In the other two cases $\M$ contains two cycles $C_1$ and $C_2$
with at most one common vertex, each having all its vertices but one of degree~$2$ in $\M$. \tb{If a leaf was deleted, restoring it changes the degree of only its support.
This support can be a vertex of degree~$2$ in $\M$ on at most one of the two cycles.
Hence at least one cycle is attached at one vertex in $\G$, and there is a vertex
of the other cycle outside it. This gives~\textup{(a)}.}
\end{proof}

\tb{By Lemma~\ref{lem:attached}, case~\textup{(a)} cannot occur if $\G$ has
exactly three distinct distance eigenvalues. In the next three lemmas let
$\M=\Theta(a,b,c)$, and let $\G$ be $\M$ or $\M$ with one leaf $v$ attached.
Write $A=\D(\M)$ and $\D=\D(\G)$. As attaching a leaf does not change any distance
in $\M$, the principal submatrix of $\D$ indexed by $V(\M)$ is $A$.}\\

\tb{Let $u,u'$ be the vertices of degree~$3$ in $\M$, and let $P_0,P_1,P_2$ be the
three $u$--$u'$ paths of lengths $L_0=a$, $L_1=b$, $L_2=c$, respectively.
Write $P_i[j]$ for the vertex reached after $j$ steps along $P_i$ from $u$.
Number $u,u'$ by $0,1$, respectively, then number the internal vertices of
$P_0,P_1,P_2$ consecutively, in that order and from $u$ to $u'$ on each path.
If a leaf is present, number it last.}\\

\tb{Let $\sigma$ be the automorphism of $\M$ given by
$\sigma P_i[j]=P_i[L_i-j]$. Choose one representative from each orbit of size two,
taking $u$ and the internal vertices $P_i[j]$ with $1\le j<L_i/2$.
The set $\mathcal R$ of these representatives has size}
\begin{equation}\label{eq:theta-dim}
\tb{d=|\mathcal{R}|=1+\sum_{i=0}^{2}\left\lfloor\frac{L_i-1}{2}\right\rfloor.}
\end{equation}
For each $x\in\mathcal{R}$, put $f_x=e_x-e_{\sigma x}\in\R^{V(\M)}$. Every \tb{\emph{odd}} vector $g\in\R^{V(\M)}$ (that is,
$g_{\sigma z}=-g_z$ for all $z\in V(\M)$) expands uniquely as $g=\sum_{z\in\mathcal{R}}g_zf_z$. Define the
$\mathcal{R}\times\mathcal{R}$ integer matrix $M$ by
\[
M_{xy}=d_\M(x,\sigma y)-d_\M(x,y)\qquad(x,y\in\mathcal{R}).
\]
Because $\sigma$ is an involution preserving distances, $M$ is symmetric, $A$ commutes with $\sigma$, and
\[
Af_x=-\sum_{z\in\mathcal{R}}M_{zx}f_z\qquad(x\in\mathcal{R}),
\]
so that $-M$ is the matrix of $A$ on the \tb{space of odd vectors.}\\

\begin{lemma}\label{lem:odd}
\tb{The matrix $M$ is entrywise positive. If $x\in\mathcal R$ is at position $i$
on a path of length $L$, where $1\le i<L/2$, then the principal submatrix on
$\{u,x\}$ is positive semidefinite and is singular if and only if $L-2i=a$.}

\tb{If $\G$ has exactly three distinct distance eigenvalues and $d\ge2$, then
there are real numbers $R>t$ with $0\le t<1$ and a positive unit vector
$z\in\R^{\mathcal R}$ such that}
\[
M=tI+(R-t)zz^\top.
\]
\tb{If, in addition, the leaf is attached at a vertex not fixed by $\sigma$,
then $\mu=t=0$.}
\end{lemma}
\begin{proof}
\tb{Since each representative $x\in\mathcal{R}$ belongs
to an orbit of size two, we have $x\neq\sigma x$,
and hence
\[
  M_{xx}=d_{\Omega}(x,\sigma x)>0.
\]
We have $M_{uu}=d_\M(u,u')=a$. Let $x$ be an internal representative at
position $i$ on a path of length $L$, put $h=L-2i$ and let $\ell$ be the
shorter of the other two path lengths.} \tb{Then}
$d_\M(u,x)=i$ and $d_\M(u,\sigma x)=\min(L-i,i+\ell)$,
so $M_{ux}=\min(h,\ell)=\min(h,a)$; indeed, if $\ell>a$, then $x$ lies on the path
of length $a$ and $h<a<\ell$. \tb{A shortest path from $x$ to $\sigma x$ either
stays on this path (length $h$) or goes through $u$ and $u'$ (minimum length
$2i+\ell$). Thus the principal
submatrix on $\{u,x\}$ is}
\[
\tb{\begin{pmatrix}
 a & \min(a,h)\\
 \min(a,h) & q
\end{pmatrix},\qquad q=\min(h,2i+\ell).}
\]
\tb{As $2i+\ell>a$, its determinant is $h(a-h)>0$ if $h<a$, zero if $h=a$,
and $a(q-a)>0$ if $h>a$. This proves the assertion about the principal submatrix.}\\

\tb{It remains to show that $M_{xy}>0$ for distinct internal representatives
$x,y$. If they lie on the same path of length $L$ at positions $i<j<L/2$,
then $d_\M(x,y)\le j-i$, whereas}
\[
\tb{d_\M(x,\sigma y)=\min\{L-i-j,i+\ell+j\}>j-i.}
\]
\tb{If they lie on different paths of lengths $L,L'$ at positions $i,j$,
respectively, then $d_\M(x,y)\le i+j$. The routes from $x$ to $\sigma y$
through just one of $u,u'$ have lengths $i+L'-j$ and $L-i+j$.
Those using the third path, of length $\ell'$, have lengths $i+\ell'+j$ and
$L-i+\ell'+L'-j$. All four lengths exceed $i+j$, since $2i<L$ and $2j<L'$.}\\

\tb{Now suppose that $d\ge2$ and that $\G$ has exactly three distinct distance
eigenvalues $\rho>\mu>\nu$. Put $E=(A-\mu I)(A-\nu I)$ and
$x=\alpha|_{V(\M)}$. By Lemma~\ref{lem:perron},}
\begin{equation}\label{eq:theta-E}
E+\eta\eta^\top=xx^\top,
\end{equation}
\tb{where $\eta=0$ if $\G=\M$, and $\eta=\one+Ae_w$ if a leaf $v$ is attached
at $w$. Indeed, in the latter case $\eta$ is the column of distances from $v$
to $V(\M)$, and the principal submatrix of $\D^2$ on $V(\M)$ is $A^2+\eta\eta^\top$.}
Applying the action of $A$ on odd vectors twice gives
\begin{equation}\label{eq:theta-Ef}
(Ef_{x'})_y=\bigl(M^2+(\mu+\nu)M+\mu\nu I\bigr)_{yx'}\qquad(x',y\in\mathcal{R}).
\end{equation}

Suppose first that $\G=\M$ or that the leaf is attached at a vertex fixed by $\sigma$. Then $\eta$ is $\sigma$-invariant
and orthogonal to every odd vector $f$, so that~\eqref{eq:theta-E} gives $Ef=(x^\top f)x$. Since $E$ commutes with $\sigma$,
the vector $Ef$ is odd, while $x$ is positive; hence $x^\top f=0$ and $Ef=0$. By~\eqref{eq:theta-Ef},
\[
(M+\mu I)(M+\nu I)=0.
\]
\tb{Since $M$ is symmetric and entrywise positive, its largest eigenvalue $R$
is simple and has a positive unit eigenvector $z$ by the Perron--Frobenius theorem.
As $d\ge2$, the preceding equation implies that $R=-\nu$ and that all other
eigenvalues are $t=-\mu$. Hence $M=tI+(R-t)zz^\top$. For
$y\in\mathcal R\setminus\{u\}$, the principal minor considered above gives}
\[
\tb{0\le M_{uu}M_{yy}-M_{uy}^2
       =t\bigl(M_{uu}+(R-t)z_y^2\bigr).}
\]
\tb{Thus $t\ge0$, and Lemma~\ref{lem:bounds} gives $t=-\mu\le\sqrt3-1<1$.}\\

Now let the leaf $v$ be attached at a vertex $w$ with $w\neq\sigma w$, let $z_0\in\mathcal{R}$ represent the orbit
$\{w,\sigma w\}$, and put $\varepsilon=-1$ if $w=z_0$ and $\varepsilon=1$ otherwise. Since $\one$ is orthogonal to
odd vectors,
\[
\eta^\top f_y=(Af_y)_w=\varepsilon M_{yz_0}\qquad(y\in\mathcal{R}).
\]
\tb{Put $x_s=x+x\circ\sigma$. Then $x_s$ is positive and $\sigma$-invariant.
Since $E$ commutes with $\sigma$, $Ex_s$ is $\sigma$-invariant and hence
$f^\top Ex_s=0$ for every odd vector $f$.} Applying~\eqref{eq:theta-E} to $x_s$ and
pairing with an odd vector $f$ gives $(\eta^\top x_s)(\eta^\top f)=(x^\top x_s)(x^\top f)$, that is,
\[
x^\top f=\kappa\,\eta^\top f\quad\text{for every odd } f,\qquad \kappa=\frac{\eta^\top x_s}{x^\top x_s}>0.
\]
\tb{The $V(\M)\times\{v\}$ block of $Q=\alpha\alpha^\top$ gives
$A\eta-(\mu+\nu)\eta=\alpha_v x$. Put $m=Me_{z_0}$. For $y\in\mathcal R$ we have
$f_y^\top A\eta=-\varepsilon(Mm)_y$ and $f_y^\top\eta=\varepsilon m_y$.
Taking the inner product with $f_y$ therefore gives}
\[
Mm=R'm,\qquad R'=-(\mu+\nu)-\kappa \tb{\alpha_v}<-(\mu+\nu).
\]
\tb{Since $Ef_{y'}$ is odd, for $y,y'\in\mathcal R$ we have}
\[
\tb{2(Ef_{y'})_y=f_y^\top Ef_{y'}
  =(x^\top f_y)(x^\top f_{y'})-(\eta^\top f_y)(\eta^\top f_{y'}).}
\]
\tb{Substituting in~\eqref{eq:theta-Ef} gives}
\[
M^2+(\mu+\nu)M+\mu\nu I=\beta'mm^\top,\qquad \beta'=\frac{\kappa^2-1}{2}.
\]
The vector $k=m-R'e_{z_0}$ satisfies $Mk=0$ \tb{since $Me_{z_0}=m$.
It is nonzero because $d\ge2$ and $m$ is positive. By the Perron--Frobenius
theorem, $R'>0$ is the largest eigenvalue of $M$. As $M$ is symmetric, $m^\top k=0$.}
Applying $M^2 + (\mu + \nu)M + \mu\nu I = \beta'mm^\top$ to $k$, and using $Mk = 0$ and $m^\top k = 0$, we obtain
$\mu\nu k = 0$. Moreover, as $\nu\le-2$, we obtain
$\mu=0$; in particular $R'<-\nu$ and $M^2+\nu M=\beta'mm^\top$.\\

\tb{The subspace $m^\perp$ is invariant under $M$. On this subspace
$M^2+\nu M=0$, so the only possible eigenvalues are $0$ and $-\nu$.
Since $-\nu>R'$, the restriction of $M$ to $m^\perp$ is zero.
Thus $M=R'zz^\top$ with $z=m/\|m\|$, so we may take $R=R'$ and $t=0$.}
\end{proof}

\begin{lemma}\label{lem:triples}
\tb{If $\G$ has exactly three distinct distance eigenvalues, then $(a,b,c)$
is one of the following eight triples:}
\[
\tb{(1,2,2),\ (2,2,2),\ (1,2,3),\ (1,2,4),\
    (1,3,3),\ (2,2,3),\ (2,2,4),\ (2,4,4).}
\]
\end{lemma}
\begin{proof}
If $d=1$, then~\eqref{eq:theta-dim} forces all three paths to have length at most $2$, which gives $(1,2,2)$ and
$(2,2,2)$. If $d=2$, two paths have length at most $2$ and the third has length $3$ or $4$, which gives
$(1,2,3)$, $(1,2,4)$, $(2,2,3)$ and $(2,2,4)$.\\

Let $d\ge 3$, and take three distinct representatives $x_1,x_2,x_3$. By \tb{Lemma~\ref{lem:odd}},
\[
t=M_{x_1x_1}-\frac{M_{x_1x_2}M_{x_1x_3}}{M_{x_2x_3}}
\]
is rational, \tb{since $M$ is an integer matrix and its entries are positive.
Also, the principal submatrix of $M-tI$ on $\{x_1,x_2\}$ has determinant zero.
Thus $t$ is a root of the monic integer polynomial}
\[
\tb{(X-M_{x_1x_1})(X-M_{x_2x_2})-M_{x_1x_2}^2.}
\]
\tb{It follows that $t$ is an integer. As $0\le t<1$, we have $t=0$.
Hence $M$ has rank one. By Lemma~\ref{lem:odd}, $L-2i=a$ for each internal
representative at position $i$ on a path of length $L$.} A path of length at
least $5$ has \tb{at least two internal representatives} with different values of $L-2i$, and if $a\ge3$ the shortest path has a
representative with $L-2i=a-2$; \tb{hence} every path has length at most $4$ and $a\le2$. A path of length $3$ or $4$ has one
representative, with $L-2=a$. As $d\ge3$, at least two paths have length $a+2$, which leaves $(1,3,3)$ and $(2,4,4)$.
\end{proof}

\begin{lemma}\label{lem:theta}
\tb{If $\G$ has exactly three distinct distance eigenvalues, then
$\G=\M\cong\Theta(2,2,2)\cong K_{2,3}$.}
\end{lemma}
\begin{proof}
\tb{Use the vertex numbering fixed above. For $i\ne j$, put}
\[
\tb{B_{ij}=\bigl(\D_{ij},(\D^2)_{ij},(\D^3)_{ij}\bigr),\qquad
\Delta=\det\begin{pmatrix}B_{01}\\ B_{03}\\ B_{23}\end{pmatrix}.}
\]
\tb{Since $\D$ is symmetric and has precisely the eigenvalues $\rho,\mu,\nu$,
we have $(\D-\rho I)(\D-\mu I)(\D-\nu I)=0$. Thus for $i\ne j$,}
\[
\tb{(\D^3)_{ij}=(\rho+\mu+\nu)(\D^2)_{ij}
          -(\rho\mu+\rho\nu+\mu\nu)\D_{ij}.}
\]
\tb{It follows that any three rows $B_{ij}$ with $i\ne j$ are linearly
dependent. In particular, $\Delta=0$.}\\

\tb{Table~\ref{tab:theta-det} gives $\Delta$ for the eight triples in
Lemma~\ref{lem:triples}. Without a leaf, $\D=A$. With a leaf at $w$ we use}
\[
\tb{\D=\begin{pmatrix}
 A & \eta\\
 \eta^\top & 0
\end{pmatrix},\qquad \eta=\one+Ae_w.}
\]
\tb{For example, for $\Theta(1,2,2)$ without a leaf the rows $B_{01}$,
$B_{03}$ and $B_{23}$ are $(1,2,9)$, $(1,3,11)$ and $(2,2,18)$, respectively,
giving $\Delta=4$.}\\

\begin{table}[!htb]
\centering
\caption{\tb{Values of $\Delta$ for $\M=\Theta(a,b,c)$ and for $\M$ with one leaf
attached. The last column lists the values in order of the support
$w=0,1,\ldots,|V(\M)|-1$.}}
\label{tab:theta-det}
\small
\renewcommand{\arraystretch}{1.10}
\tb{\begin{tabular}{@{}crl@{}}
\toprule
$(a,b,c)$ & No leaf & One leaf, by support\\
\midrule
$(1,2,2)$ & $4$ & $2,\ 0,\ 20,\ 40$\\
$(2,2,2)$ & $0$ & $-96,\ -96,\ 264,\ 96,\ -168$\\
$(1,2,3)$ & $11$ & $3,\ -52,\ -3,\ 129,\ 102$\\
$(1,2,4)$ & $51$ & $43,\ 31,\ 77,\ 170,\ 462,\ -52$\\
$(1,3,3)$ & $296$ & $480,\ 552,\ 352,\ 288,\ 1038,\ 1132$\\
$(2,2,3)$ & $-82$ & $-270,\ -370,\ 145,\ 53,\ -388,\ -272$\\
$(2,2,4)$ & $-764$ & $-1340,\ -1852,\ -888,\ -600,\ -1712,\ -2260,\ -1920$\\
$(2,4,4)$ & $-896$ & $-1712,\ -928,\ -1018,\ -920,\ 1072,\ -2932,\ -2596,\ -2784,\ -2528$\\
\bottomrule
\end{tabular}}
\end{table}

\tb{There are just two zero entries. For $\Theta(1,2,2)$ with a leaf at
vertex~$1$, the determinant with rows $B_{02},B_{12},B_{23}$ is $8$, a
contradiction. Hence only $\Theta(2,2,2)$ without a leaf remains.}
\end{proof}

\begin{proof}[\tb{Proof of Theorem~\ref{thm:bicyclic}}]
The bipartition of $K_{2,3}$ is an equitable partition of its distance matrix,
with quotient matrix \tb{$\left(\begin{smallmatrix}2&3\\2&4\end{smallmatrix}\right)$.
This matrix has eigenvalues $3\pm\sqrt7$. The vectors whose entries sum to zero
on each part form a three-dimensional eigenspace for $-2$. Hence}
\[
\tb{\det(xI-\D(K_{2,3}))=(x+2)^3(x^2-6x+2),}
\]
\tb{so $K_{2,3}$ has exactly three distinct distance eigenvalues.}

Conversely, let $\G$ be \tb{a connected} bicyclic \tb{graph} with exactly three distinct distance eigenvalues.
\tb{Since $\G$ is not a star and has at least four vertices, Corollary~\ref{cor:oneleaf}
and Lemma~\ref{lem:supportdeg} show that the hypotheses of Lemma~\ref{lem:bistructure}
hold. Case~\textup{(a)} contradicts Lemma~\ref{lem:attached}. In cases~\textup{(b)}
and~\textup{(c)}, Lemma~\ref{lem:theta} gives $\G\cong K_{2,3}$.}
\end{proof}

\section{\tb{An infinite family}}\label{sec:rmfamily}

Throughout this section, $m\ge 4$ is an integer, $d=2^m$, and $P=\mathbb{F}_2^m$.
A \emph{word} is a map $x\colon P\to\mathbb{F}_2$, written $p\mapsto x_p$; its weight
$\operatorname{wt}(x)$ is the size of its support, and $h(x,y)=\operatorname{wt}(x+y)$ is
the Hamming distance. Let $\delta_p$ be the word with support $\{p\}$. Let $\mathcal{E}$ be
the space of even words, of size $2^{d-1}$, and let $\mathcal{C}=\tb{\RM(1,m)}$ be the
space of the $2d$ affine words $f_{a,b}(p)=a\cdot p+b$ ($a\in P$, $b\in\mathbb{F}_2$).
A nonconstant affine word takes each value on half of $P$, so the nonzero codewords have
weight $d/2$ or $d$; in particular $\mathcal{C}\subseteq\mathcal{E}$, and distinct codewords
are at Hamming distance at least $d/2\ge8$. We set $V=\mathcal{E}\setminus\mathcal{C}$ and
$N=|V|=2^{d-1}-2d$, and \tb{recall that $x\sim y$ in $\G_m$ if and only if $h(x,y)=2$.}
The graph on $\mathcal{E}$ with the same adjacency is the halved $d$-cube, which has exactly
three distinct distance eigenvalues, one of them~$0$ \cite[Theorem~4.7]{KoolenAbdullahGebremichelHayat2024}.\\

\begin{proof}[\tb{Proof of Theorem~\ref{thm:rmfamily}}]
\emph{Distances.} \tb{Each edge changes two coordinates, so any path from $x$ to $y$
has length at least $h(x,y)/2$. We show by induction on $h(x,y)/2$ that a path
of this length exists. The cases $h(x,y)=0$ and $h(x,y)=2$ are immediate.
If $h(x,y)\ge4$, choose three distinct coordinates $p,q,\ell$ on which $x$ and
$y$ differ. The two even words}
\[
\tb{x+\delta_p+\delta_q \qquad\text{and}\qquad x+\delta_p+\delta_\ell}
\]
\tb{are at Hamming distance $2$ from each other. Since distinct codewords
are at Hamming distance at least $d/2\ge8$, at least one of the two words
belongs to $V$. It is adjacent to $x$ and at Hamming distance $h(x,y)-2$
from $y$. The induction hypothesis now gives the required path.
Thus $\G_m$ is connected and $d_{\G_m}(x,y)=h(x,y)/2$.}\\

\emph{Degrees and triangles.} \tb{Put $B=\binom{d}{2}$. Every vertex of the
halved $d$-cube has degree $B$. No word is at Hamming distance~$2$ from two
distinct codewords, since these would be at Hamming distance at most~$4$.
Each of the $2d$ deleted words therefore has $B$ neighbours in $V$, and
these neighbourhoods are pairwise disjoint. Consequently $\G_m$ has}
\[
\tb{2dB\ \text{vertices of degree } B-1
\qquad\text{and}\qquad
N-2dB\ \text{vertices of degree } B.}
\]
\tb{Both degrees occur. Indeed, a word of weight~$2$ loses the neighbour~$0$,
whereas every word at Hamming distance~$2$ from a word of weight~$4$ has
weight $2$, $4$ or $6$ and hence belongs to $V$. Thus $\G_m$ is not regular.
For distinct $p,q,\ell\in P$, the words $\delta_p+\delta_q$,
$\delta_p+\delta_\ell$ and $\delta_q+\delta_\ell$ form a triangle,
so $\G_m$ is not bipartite.}\\

\tb{\emph{Diameter.} The all-one word $\mathbf{1}$ belongs to $\mathcal C$.
Since $\mathcal C$ is a subspace of $\mathcal E$, we have
$x+\mathbf{1}\in V$ for every $x\in V$. These two words differ in all $d$
coordinates, so the distance formula gives $\diam\G_m=d/2=2^{m-1}$.}\\

\emph{The spectrum.} Let $Z$ be the $V\times P$ matrix with entries $Z_{x,p}=(-1)^{x_p}$.
\tb{Since $(ZZ^\top)_{xy}=d-2h(x,y)$, the distance formula yields}
\[
\D=\tfrac14\,(dJ-ZZ^\top).
\]
For distinct $p,q\in P$, the map $x\mapsto(x_p,x_q)$ \tb{is a linear surjection
onto $\F_2^2$ on each of $\mathcal E$ and $\mathcal C$. For $\mathcal E$,
prescribe the two bits and use a third coordinate to ensure even weight.
For $\mathcal C$, given $s,t\in\F_2$, choose $a$ such that
$a\cdot(p+q)=s+t$, which is possible since $p+q\ne0$, and put
$b=s+a\cdot p$. Then $f_{a,b}(p)=s$ and $f_{a,b}(q)=t$.}
\tb{Thus} each of the four fibres meets $\mathcal{E}$ in $2^{d-3}$ words and
$\mathcal{C}$ in $d/2$ words, and therefore meets $V$ in $N/4$ words.
\tb{It follows that}
\[
\tb{Z^\top Z=NI_d,\qquad Z^\top\one=0.}
\]
\tb{Consequently}
\[
\tb{\D\one=\frac{dN}{4}\one,\qquad \D Z=-\frac N4 Z.}
\]
\tb{The first equality shows that $\G_m$ is transmission-regular.
The $d$ columns of $Z$ are mutually orthogonal and orthogonal to $\one$.
The matrix $\D$ vanishes on the orthogonal complement of the subspace
spanned by $\one$ and the columns of $Z$. This gives the eigenvalues $dN/4$, $0$ and $-N/4$
with multiplicities $1$, $N-d-1$ and $d$, respectively.
Since every word of weight $2$ belongs to $V$, we have
\[
  N\geq \binom{d}{2}>d+1
\]
for $d\geq 16$. Hence all three eigenvalues occur.
Finally, $N=2^{d-1}-2d$ increases strictly with $m$, so the graphs
$\G_m$ are pairwise nonisomorphic.}
\end{proof}

\section{\tb{A further problem}}\label{conc}

\tb{The tree case was settled in~\cite{ZhangLin2023,HayatKhanAlenazi2024}.
Theorems~\ref{thm:unicyclic} and~\ref{thm:bicyclic} settle the unicyclic and
bicyclic cases. By Corollary~\ref{cor:oneleaf} and Lemma~\ref{lem:attached},
a connected tricyclic graph with exactly three distinct distance eigenvalues
has at most one leaf and contains no cycle attached at just one vertex.}

\begin{problem}\label{prob:tricyclic}
\tb{Determine the connected tricyclic graphs with exactly three distinct distance eigenvalues.}
\end{problem}

\section*{Declarations}

\noindent\textbf{Competing interests}\\
The authors declare that they \tb{have no competing interests.}\\[2mm]
\noindent\textbf{Data availability}\\
No data was used for the research described in the article. \\[2mm]
\noindent\textbf{Authors' contributions}\\
All authors contributed equally to this work.\\[2mm]
\noindent\textbf{Declaration of generative AI and AI-assisted
technologies in the manuscript preparation process}\\
During the preparation of this work, the authors used
ChatGPT (OpenAI) to improve the language and clarity
of the manuscript and to assist in reviewing mathematical
arguments and calculations. The authors subsequently
reviewed and edited the content as necessary and take
full responsibility for the content of the published article.

\end{document}